\documentclass[11pt,letterpaper]{article}
\usepackage[hmargin=0.92in,vmargin=0.87in,headheight=14pt]{geometry}
\usepackage[T1]{fontenc}
\usepackage{lmodern,amsmath,amssymb,amsthm,microtype,booktabs,fancyhdr}
\usepackage{float}\usepackage[hidelinks]{hyperref}
\hypersetup{pdftitle={A further improvement of Bruck's completion theorem},pdfauthor={T. L. Alderson}}
\newtheorem{theorem}{Theorem}[section]
\newtheorem{lemma}[theorem]{Lemma}

\newtheorem{proposition}[theorem]{Proposition}
\newcommand{\C}{\mathcal C}
\newcommand{\E}{\mathcal E}
\newcommand{\ip}[2]{\langle #1,#2\rangle}
\newcommand{\N}{\Gamma}
\newcommand{\one}{\mathbf 1}

\title{\bfseries A further improvement of Bruck's completion theorem}
\author{T.~L. Alderson\\[3pt]\small Department of Mathematics and Statistics\\
\small University of New Brunswick, Saint John, Canada}
\date{}
\begin{document}
\maketitle
\setlength{\abovedisplayskip}{7pt plus 2pt minus 2pt}
\setlength{\belowdisplayskip}{7pt plus 2pt minus 2pt}
\newcommand{\ind}{\one}
\newcommand{\calC}{\C}
\newcommand{\norm}[1]{\lVert #1\rVert}
\begin{abstract}
Bruck gave a quartic sufficient bound on the order of a net of deficiency $d$ for completion to an affine plane. Metsch replaced the quartic by a cubic with leading coefficient $8/3$. We prove that for $d\ge3$ the completion exists and is unique if $n\ge d^3+\sqrt2\,d^{5/2}+\tfrac{11}{4}d^{9/4}$. A second bound, stronger for $3\le d\le12$, improves on Metsch's residue-dependent bound for every $d\ge5$. The main step is a covering theorem. For $d\ge3$ and $n\ge16d^2$ it suffices that each noncollinear pair lie in a partial transversal of size at least $4d\sqrt n$. Under this hypothesis two weighted counts show that every maximal partial transversal of at least this size is a transversal and that each noncollinear pair lies in exactly one such transversal. Stated for graphs, the main theorem shows that a pseudo net-graph of order $n$ and degree $d$, with $n$ as above, is the collinearity graph of a unique net of degree $d$.
\end{abstract}

\noindent\textbf{Keywords:} net, affine plane, completion, strongly regular graph, orthogonal array, mutually orthogonal Latin squares.

\noindent\textbf{MSC 2020:} 51E14, 05B15, 05E30.

\section{Introduction}
A \emph{net} of order $n$ consists of $n^2$ points and a number of parallel classes of lines. This number is its \emph{degree}. Each class partitions the points into $n$ lines of size $n$, and two lines from distinct classes meet in exactly one point. A net of degree $n+1-d$ has \emph{deficiency} $d$. A \emph{completion} adjoins $d$ further parallel classes so as to give an affine plane on the same points. Two completions are the same when the added lines are the same sets of points. A \emph{partial transversal} is a set of points meeting each line in at most one point, and a \emph{transversal} is a partial transversal of size $n$. Thus the lines to be added are transversals. Two points on no common line are \emph{noncollinear}. These are the pairs missing from the net, and each must lie on one of the added lines.

When does a net have a completion? Bruck \cite[Theorems 3.1 and 4.3]{Bruck} separated two questions. On uniqueness, he showed that there is at most one completion when $n>(d-1)^2$. On existence, he gave a sufficient bound on $n$ with leading term $d^4/2$. Metsch \cite[Corollaries 2.5 and 2.6]{Metsch} replaced the quartic by a cubic. In its simpler form his condition is
\[
 3n>8d^3-18d^2+8d+4.
\]
Thus his leading coefficient is $8/3$. Bruck himself had suggested \cite[p.~423]{Bruck} that a cubic with leading coefficient $2$ might be within reach. Our purpose is to show that the leading coefficient may be taken to be $1$.

\subsection{The main results}

For $d\ge3$ put
\[
 F(d)=d^3+\sqrt2\,d^{5/2}+\tfrac{11}{4}d^{9/4},\qquad
 F_0(d)=\tfrac{41}{20}d^2(d-1)-d^2+3d .
\]
\begin{theorem}\label{main}
Every net of order $n$ and deficiency $d\ge3$ has a unique completion if
\[
 n\ge\min\{F(d),F_0(d)\}.
\]
Under the same condition every pseudo net-graph of order $n$ and degree $d$ (see Section~\ref{graph}) is the collinearity graph of a unique net of degree $d$.
\end{theorem}
The smaller bound is $F_0(d)$ through $d=12$ and $F(d)$ thereafter. Indeed it suffices to compare at $12$ and $13$, since $F(d)/d^3$ decreases and $F_0(d)/d^3$ increases for $d\ge 2$.

\noindent\textbf{Comment.} The first statement follows from the second, applied to the graph of missing pairs. The leading coefficient is one, against Metsch's $8/3$ and the $2$ suggested by Bruck. We do not know whether the exponent $3$ can be lowered; see the Question in Section~\ref{examples}.

The two bounds arise from the same question. How large must partial transversals be before covering every missing pair forces a completion? The following form of our covering theorem isolates the geometric conclusion.

\begin{theorem}\label{netcover}
Let $d\ge3$ and $n\ge16d^2$. If each noncollinear pair of a net of order $n$ and deficiency $d$ belongs to a partial transversal of size at least $4d\sqrt n$, then every maximal partial transversal of at least this size is a transversal, and each noncollinear pair belongs to exactly one such transversal. In particular, the net has a unique completion.
\end{theorem}
\noindent\textbf{Comment.} The hypothesis asks for one partial transversal for each pair, and nothing is assumed about how these meet. When $n\sim d^3$ their required size is a vanishing fraction of $n$. Thus from small beginnings the whole plane is recovered. The theorem does not say how the partial transversals are to be found. That is the business of Section~\ref{density}, and it is there that the cubic term enters.

\subsection{Outline of proof}
Join each noncollinear pair by an edge (Section~\ref{graph}). The lines sought are cliques of size $n$. We use signed weights to control the intersections of large maximal cliques. A second weighting measures how often their incidences exceed those required for a partition of the edges. A dimension comparison on the vertices with excess (Section~\ref{coversection}) then forces every clique in the cover to have size $n$ and every edge to occur exactly once.

To find a cover we count paths in a neighbourhood (Section~\ref{density}). The resulting estimate on the average degree in the common neighbourhood of an edge puts every edge in a large clique. For the auxiliary cubic $F_0(d)$ (Section~\ref{auxsection}) these cliques are so large that two of them cannot share an edge. For $F(d)$ (Section~\ref{sharp}) the covering cliques may overlap. We then modify the excess weighting at vertices of large excess and, for large $d$, refine the local count by successively removing cliques. The proof is thus a pleasant mixture of counting and a little linear algebra. In preferring to count we follow Bruck, who found that counting in two ways often gave ``a simpler alternative to proofs involving matrix calculations'' \cite[p.~426]{Bruck}. Section~\ref{examples} gives numerical examples, the consequences for orthogonal arrays and Latin squares, and a question.

\subsection{Earlier work}
The connection between nets and strongly regular graphs goes back to Bruck \cite{Bruck} and Bose \cite{Bose}. Neumaier \cite{Neu} studied strongly regular graphs with prescribed smallest eigenvalue, of which the pseudo net-graphs, with smallest eigenvalue $-d$, are an instance. Metsch \cite[Corollary 1.3]{Metsch} gave conditions under which large maximal cliques form a partial linear space. Koolen, Lv, Markowsky and Park use the rank of a line-vertex incidence matrix after the edges have been partitioned into cliques \cite[Lemma 3.2]{KLMP}. They obtain geometric parameters under suitable hypotheses \cite[Lemma 4.2]{KLMP} and an orthogonal array completion bound with leading coefficient $8/3$ \cite[Corollary A.1]{KLMP}. Our argument, by contrast, begins with a cover. The dimension comparison is made only on the set of vertices with excess, and an edge may lie in several of the cliques. This is why cliques of size $4d\sqrt n$ suffice.

Dbouk, Germany, Mouawad and Najem \cite[Appendix B, Lemma B.1]{DGMN} also compare ranks on a set of exceptional vertices, after establishing unique coverage. Their hypotheses imply $k\mu/\lambda^2\to0$ in the notation of \eqref{params} below. For $n\sim Cd^3$ this ratio tends to $1/C$, not to $0$. Thus their result does not apply to orders cubic in $d$, which is the range of our main theorem. The order of the argument also differs. We do not assume unique coverage. We begin with a cover, and unique coverage is a consequence of the dimension comparison.

\section{The graph of missing pairs}\label{graph}
Throughout let $d\ge3$ and $4n>d^2$. The second condition is used once, in Lemma~\ref{full}, and it holds whenever our theorems apply. We first translate the problem into the language of graphs, as Bruck did. Join distinct points of a net if they are noncollinear. This is the \emph{graph of missing pairs} of the net. Cliques in this graph are precisely the partial transversals. Following Bruck \cite[Section 4]{Bruck}, we call a strongly regular graph with parameters
\begin{equation}\label{params}
 v=n^2,\qquad k=d(n-1),\qquad
 \lambda=n+d^2-3d,\qquad \mu=d(d-1)
\end{equation}
a \emph{pseudo net-graph} of order $n$ and degree $d$. Here $k$ is the valency, and $\lambda,\mu$ count common neighbours of adjacent and distinct nonadjacent vertices, respectively.

To check these parameters for the graph of missing pairs, let $[x]$ be the union of the $n+1-d$ lines through $x$. Then $|[x]|=1+(n+1-d)(n-1)$, and the neighbours of $x$ are the points outside $[x]$. If $x,y$ are noncollinear, and so adjacent, then $|[x]\cap[y]|=(n+1-d)(n-d)$, one point for each ordered pair of distinct classes. If they are collinear, and so nonadjacent, the common line contributes $n$ points and the remaining classes contribute $(n-d)(n-d-1)$ further points. Subtracting $|[x]\cup[y]|$ from $n^2$ gives \eqref{params}.

\subsection*{A counting lemma}
The net is about to be forgotten, and only the graph will remain. We therefore look for a substitute for the lines. A \emph{weighting} is a real function on the points, and its total weight is the sum of its values. Write $y\sim x$ when $y$ is adjacent to $x$. For a weighting $w$ of total weight zero, write $w(X)=\sum_{y\in X}w(y)$ for a set $X$ of points. Summing over the lines $X$ through $x$ gives
\[
 nw(x)-\sum_{X\ni x}w(X)=d\,w(x)+\sum_{y\sim x}w(y).
\]
Indeed, the line sums count $x$ exactly $n+1-d$ times and every other point collinear with $x$ once. Since $w$ has total weight zero, $x$ and the points collinear with it carry weight $-\sum_{y\sim x}w(y)$. The right side refers only to the graph. This suggests attaching to each weighting $w$ the weighting on the right, which makes sense in any graph with parameters \eqref{params}.

We now work with such a graph $G$, with vertex set $V$. For weightings $w,w'$ write $\ip{w}{w'}=\sum_x w(x)w'(x)$, $\|w\|^2=\ip{w}{w}$ and $w(V)=\sum_xw(x)$. Let $f_x$ be the weighting that gives $x$ weight $d$, each neighbour of $x$ weight $1$ and all other vertices weight zero. For a weighting $w$ put
\[
 g_w=\sum_x w(x)f_x,\qquad\text{so that}\qquad
 g_w(z)=d\,w(z)+\sum_{y\sim z}w(y).
\]
We make repeated use of the following count.

\begin{lemma}[Counting lemma]\label{counting}
For all weightings $w,w'$,
\begin{equation}\label{smooth}
 \ip{g_{w'}}{g_w}=n\ip{w'}{g_w}+\mu\,w'(V)\,w(V).
\end{equation}
In particular, for every weighting $w$,
\begin{equation}\label{weight}
 d\sum_x w(x)^2+2\sum_{xy\in E(G)}w(x)w(y)
 =\frac1n\bigl(\|g_w\|^2-\mu\,w(V)^2\bigr)\ge\frac dn\,w(V)^2\ge0 ,
\end{equation}
where each unordered edge occurs once.
\end{lemma}
\begin{proof}
The number $\ip{f_x}{f_y}$ counts the common neighbours of $x$ and $y$, together with the contributions of the endpoints. Its three possible values are $d^2+k$, $2d+\lambda$ and $\mu$, according as $x=y$, $x\sim y$ or neither. By \eqref{params} these are $nd+\mu$, $n+\mu$ and $\mu$. Hence
\[
 \ip{f_x}{f_y}=n f_x(y)+\mu .
\]
Multiply by $w'(x)w(y)$ and sum over all $x$ and $y$. Since $f_x(y)=f_y(x)$, we have $\sum_y w(y)f_x(y)=g_w(x)$, and this gives \eqref{smooth}. Now let $w'=w$. The left side of \eqref{weight} is $\ip{w}{g_w}$, and \eqref{smooth} gives $n\ip{w}{g_w}=\|g_w\|^2-\mu\,w(V)^2$. Each $f_x$ has total weight $d+k=dn$, so that $g_w(V)=dn\,w(V)$. There are $n^2$ vertices. By the Cauchy--Schwarz inequality, $\|g_w\|^2\ge g_w(V)^2/n^2=d^2w(V)^2$, and $d^2-\mu=d$.
\end{proof}

Thus the quadratic form on the left of \eqref{weight} is nonnegative. This is the substitute for the lines. In the language of eigenvalues it says that the least eigenvalue of $G$ is at least $-d$, though we shall not need that language.

We shall also need the fact that a clique in such a graph has at most $n$ vertices, together with the case of equality. This is Bruck's Lemma~4.1 and its corollary, and for these parameters it is the Delsarte clique bound. The proof is Bruck's count, carried out for a clique of arbitrary size.
\begin{lemma}[Bruck {\cite[Lemma 4.1 and its corollary]{Bruck}}]\label{full}
Every clique has size at most $n$. If a clique $C$ has size $n$, then every vertex outside $C$ has exactly $d-1$ neighbours in $C$.
\end{lemma}
\begin{proof}
Let $s=|C|$, and for $z\notin C$ let $e_z$ be the number of neighbours of $z$ in $C$. Each vertex of $C$ has $k-s+1$ neighbours outside $C$, and two vertices of $C$ have $\lambda-s+2$ common neighbours outside $C$. Counting edges, and then paths of length two, between $C$ and its complement gives
\[
 \sum_{z\notin C}e_z=s(k-s+1),\qquad
 \sum_{z\notin C}e_z(e_z-1)=s(s-1)(\lambda-s+2).
\]
There are $n^2-s$ vertices outside $C$. From this and \eqref{params}, by straightforward computation,
\[
 0\le\sum_{z\notin C}\bigl(e_z-(d-1)\bigr)^2
 =(n-s)\bigl(s^2-\mu s+(d-1)^2n\bigr).
\]
The quadratic factor is positive, since its discriminant is $(d-1)^2(d^2-4n)<0$ by our standing assumption. Hence $s\le n$. If $s=n$, then $e_z=d-1$ for every $z\notin C$.
\end{proof}

We note for future reference that, for a clique $C$ of size $n$,
\begin{equation}\label{fullg}
 g_{\one_C}=n\one_C+(d-1)\one ,
\end{equation}
where $\one$ is the weighting with constant value one and $\one_C$ is the indicator of $C$, with value one on $C$ and zero elsewhere. Indeed $g_{\one_C}(z)$ is $d+n-1$ for $z\in C$ and $d-1$ otherwise, by Lemma~\ref{full}.

Call a clique of size $n$ \emph{full}. In the graph of missing pairs the full cliques are the transversals. In Bruck's terminology a full clique is a \emph{line} of $G$ \cite[Section 4]{Bruck}.

The \emph{collinearity graph} of a net joins two points when they are collinear. Thus the graph of missing pairs of a net of deficiency $d$ is the collinearity graph of the net formed by the $d$ added classes of any completion. This explains the term degree $d$ for a pseudo net-graph. Conversely, a net of degree $d$ with this collinearity graph supplies the completion. Indeed each of its lines is a clique of $n$ points, it meets each original line at most once, and each original parallel class has $n$ lines. So it meets each original line exactly once. Hence its lines are transversals, and its $d$ classes may be adjoined to the net.

\subsection*{A reproducing property}
One further tool is needed. In the dimension comparison of Section~\ref{coversection} we shall want to read off the weight $w(x)$ as an inner product of $w$ with a weighting that depends only on $x$. Put
\[
 \pi_x=\frac1n\left(f_x-\frac{d-1}{n}\one\right).
\]
We show that $\pi_x$ reproduces the weight at $x$ of certain weightings $w$, in the sense that
\begin{equation}\label{reproduce}
 \ip{\pi_x}{w}=w(x).
\end{equation}
First let $w=\one$. Since $f_x(V)=dn$, the weighting $\pi_x$ has total weight one, which is \eqref{reproduce}. Next let $w=f_y$. We saw in the proof of Lemma~\ref{counting} that $\ip{f_x}{f_y}=nf_x(y)+\mu$. Since $\mu=d(d-1)$,
\[
 \ip{\pi_x}{f_y}=\frac1n\bigl(nf_x(y)+\mu-d(d-1)\bigr)=f_x(y)=f_y(x).
\]
Finally let $w=\one_C$ for a full clique $C$. Then $\ip{f_x}{\one_C}=g_{\one_C}(x)$, and \eqref{fullg} gives
\[
 \ip{\pi_x}{\one_C}
 =\frac1n\Bigl(n\one_C(x)+(d-1)-\frac{d-1}n\,|C|\Bigr)=\one_C(x).
\]
Thus \eqref{reproduce} holds for $\one$, for every $f_y$, for the indicator of every full clique, and so for all linear combinations of these. In particular it holds for $w=\pi_x$, which is a combination of $f_x$ and $\one$. Hence
\begin{equation}\label{project}
 \|\pi_x\|^2=\pi_x(x)=\frac1n\Bigl(d-\frac{d-1}n\Bigr)\le\frac dn .
\end{equation}

\section{From a cover to a partition}\label{coversection}
We now set aside the question of how large cliques are to be found, and ask what a cover by large cliques implies. The answer is Theorem~\ref{cover}. Under either of two numerical tests, the cover is a partition of the edges into full cliques.

\smallskip
\noindent\textbf{Notation.} We collect here the notation of this section. Put $m=n-1$ and $N=\lambda$, the number of vertices in the common neighbourhood of an edge. Let $\Gamma(x)$ denote the set of neighbours of $x$. For disjoint sets $X,Y$ of vertices, $e(X,Y)$ is the number of edges between them. Fix $0<c<1$ and put $L=cm$. The family of all maximal cliques of size at least $1+L$ is $\calC$, and its elements are called \emph{members}. They play the part of Bruck's grand cliques and of Metsch's normal cliques. Finally, for any real $L>0$, not only for $L=cm$, define
\[
 I(L)=\begin{cases}
 \min\{\mu,(d-1)/(1-2(d^2-1)/L)\},& L>2(d^2-1),\\
 \mu,&\text{otherwise}.
 \end{cases}
\]

\subsection*{Large cliques meet in few points}
\begin{lemma}\label{overlap}
Let $L>0$. Two distinct maximal cliques of size at least $L$ meet in at most $I(L)$ vertices. In particular, two distinct members of $\calC$ meet in at most $I(L)$ vertices.
\end{lemma}
\begin{proof}
We first note that
\begin{equation}\label{outside}
 |\Gamma(z)\cap C|\le\mu\qquad
 \text{for every maximal clique $C$ and every $z\notin C$.}
\end{equation}
Indeed, by maximality $z$ is nonadjacent to some $u\in C$, and every neighbour of $z$ in $C$ is a common neighbour of $z$ and $u$. The intersection and union counts underlying \eqref{share} below go back to Bruck \cite[Lemma 4.2]{Bruck}. See also Metsch \cite[Lemma 1.1]{Metsch}. We sharpen the intersection estimate by a choice of signed weights.

Let $C,C'$ be the two cliques. Write $X=C\setminus C'$, $Y=C'\setminus C$ and $Z=C\cap C'$, and put $i=|Z|$. Both differences are nonempty, since the cliques are distinct and maximal. A vertex of $Y$ is adjacent to all of $Z$, so \eqref{outside} gives $i\le\mu$. A vertex of $X$ is adjacent to all of $Z$, so by \eqref{outside} applied to $C'$ it has at most $\mu-i$ neighbours in $Y$. Hence
\[
 i\le\mu,\qquad |X|,|Y|\ge L-i,\qquad e(X,Y)\le |X|(\mu-i).
\]
This settles the case $L\le2(d^2-1)$. Let $L>2(d^2-1)$ and $i>0$.

We apply \eqref{weight} to a weighting supported on $C\cup C'$. Give weights $1/|X|$, $1/|Y|$ and $-1/i$ to the vertices of $X$, $Y$ and $Z$, respectively, and weight zero elsewhere. To the left side of \eqref{weight} the vertices and edges within $X$, within $Y$ and within $Z$ contribute
\[
 \frac d{|X|}+\frac{|X|-1}{|X|},\qquad
 \frac d{|Y|}+\frac{|Y|-1}{|Y|},\qquad
 \frac d{i}+\frac{i-1}{i},
\]
that is, $1+(d-1)/|X|$, $1+(d-1)/|Y|$ and $1+(d-1)/i$. The edges between $X$ and $Z$ contribute $-2$, as do the edges between $Y$ and $Z$. The edges between $X$ and $Y$ contribute $2e(X,Y)/(|X||Y|)$. Since the left side of \eqref{weight} is nonnegative,
\[
 1\le (d-1)\Bigl(\frac1{|X|}+\frac1{|Y|}+\frac1{i}\Bigr)
 +\frac{2e(X,Y)}{|X||Y|}.
\]
Using $|X|,|Y|\ge L-i$ and $e(X,Y)\le |X|(\mu-i)$, we obtain
\[
 1\le \frac{d-1}{i}+\frac{2(d^2-1-i)}{L-i}
 \le \frac{d-1}{i}+\frac{2(d^2-1)}{L},
\]
the last step because $d^2-1\le L$. Hence $i\le(d-1)/(1-2(d^2-1)/L)$.
\end{proof}

\subsection*{The covering theorem -- two tests}
\begin{theorem}\label{cover}
Suppose that $\calC$ covers the edges of $G$. Write $I=I(L)$, $t=I-1$ and $\theta=d^2/m$. Under either of the two tests below, which we call test~1 and test~2, every member of $\calC$ is full, every edge lies in exactly one member of $\calC$, and the full cliques are the lines of a unique net of degree $d$ with collinearity graph $G$.
\begin{enumerate}
\item $2L>N+I$ and $d(1+c^{-2})/m<1$.
\item $\theta<c\le1/2$, $I\le3d-1$, and
\begin{equation}\label{two}
 \left(2c+\frac{1+c}{\sqrt {\kappa}-1}\right)\frac dL(1+\kappa t)<1,\qquad
 (1+c^2)\frac{d}{cL}\left(1+\frac{t}{(1-c)^2}\right)<1,
\end{equation}
for some $\kappa\ge\kappa_0$, where
\[
 {\kappa}_0=\begin{cases}
 4/(1-\theta)^2,&4c\ge1+3\theta,\\
 1/[2(c-\theta)(1-2c+\theta)],&4c<1+3\theta .
 \end{cases}
\]
\end{enumerate}
\end{theorem}

\noindent\textbf{Comment.} Test~1 is for cliques so large that two of them cannot share an edge. It suffices for the auxiliary cubic of Section~\ref{auxsection}. Test~2 allows the cliques to overlap, and it is this test that leads to the leading coefficient one. The number ${\kappa}_0$ has a simple interpretation. It bounds the number of overlapping pairs of members at a vertex in terms of the excess there; see \eqref{Q}.

\smallskip
The proof occupies the rest of this section.

\subsection*{Nothing in excess}
For a vertex $x$ let $r_x$ be the number of members through $x$. The $k=dm$ neighbours of $x$ are covered by the sets $C\setminus\{x\}$ with $x\in C\in\calC$, each of size at most $m$. So $r_x\ge d$. We call $h_x=r_x-d$ the \emph{excess} at $x$, and put $\E=\{x:h_x>0\}$. Our aim is to show that $\E$ is empty. We note that every full clique is a member, since it is maximal by Lemma~\ref{full} and $n\ge1+L$. In the terminology of \cite{KLMP}, a full clique is a Delsarte clique, and the vertices outside $\E$ are the Delsarte vertices.

For a member $C$ put $\varepsilon_C=1-(|C|-1)/m$, the \emph{deficit} of $C$. Thus $0\le \varepsilon_C\le1-c$, and $\varepsilon_C=0$ exactly when $C$ is full. Counting the neighbours of $x$ once more,
\begin{equation}\label{deficit}
 \sum_{C\ni x}\varepsilon_C=r_x-\frac1m\sum_{C\ni x}(|C|-1)\le r_x-d=h_x .
\end{equation}
With $f_x$ as in Section~\ref{graph}, put
\[
 M_x=\sum_{C\ni x}\ind_C-f_x,\qquad
 D_x=f_x-\sum_{C\ni x,\ |C|=n}\ind_C .
\]
Thus $M_x(x)=h_x$, and $M_x(y)=m_{xy}-1$ if the edge $xy$ lies in $m_{xy}$ members. All other weights vanish. At a vertex outside $\E$ there are exactly $d$ members, and $d$ sets of size at most $m$ cover the $dm$ neighbours. So these members are full and partition the neighbours. Hence $M_x=0$ for $x\notin \E$. Since $M_x(y)=M_y(x)$, every $M_x$ is supported on $\E$. A nonfull member lies entirely in $\E$. Now $D_x$ is the sum of the indicators of the nonfull members through $x$, less $M_x$. Consequently $D_x$ is supported on $\E$ as well.

The argument has four steps. In Step~1 a dimension count shows that one sum over $\E$ is at most another. To contradict this we compare the two sums term by term, and show that at each $x\in \E$ the inequality is reversed. Step~2 does this under test~1. Under test~2 we first bound the repetition at $x$ by the excess at $x$ (Step~3), and then treat three ranges of the excess (Step~4).

\subsection*{Step 1. A dimension comparison}
We bound the dimension of a space $U$ of weightings in two ways. From below, by elements of $U$ that are concentrated at single vertices. From above, by counting generators, where the reproducing property controls the $D_x$.

Let $U$ be the span of the weightings $D_x$, $x\in \E$, and of the indicators of the nonfull members. (For $x\notin \E$ we have $D_x=0$, since $M_x=0$ and no nonfull member passes through $x$.) Every element of $U$ is supported on $\E$, and $U$ contains every $M_x$. We claim that, for any choice of nonzero weightings $V_x\in U$, one for each $x\in \E$,
\begin{equation}\label{dim}
 \sum_{x\in \E}\frac{V_x(x)^2}{\norm{V_x}^2}
 \le\dim U\le\sum_{x\in \E}B_x,\qquad
 B_x=\frac{d+r_x}{m}+\frac{h_x}L .
\end{equation}
For the first inequality let $w_1,w_2,\dots$ be an orthonormal basis of $U$. Then $V_x(x)=\sum_i\ip{V_x}{w_i}w_i(x)$ and $\sum_i\ip{V_x}{w_i}^2=\norm{V_x}^2$. By the Cauchy--Schwarz inequality,
\[
 V_x(x)^2\le\norm{V_x}^2\sum_i w_i(x)^2 .
\]
Divide by $\norm{V_x}^2$ and sum over $\E$. Since each $w_i$ is supported on $\E$,
\[
 \sum_{x\in \E}\sum_i w_i(x)^2=\sum_i\norm{w_i}^2=\dim U .
\]
For the second inequality let $U_0$ be the span of the $D_x$, and now let $w_1,w_2,\dots$ be an orthonormal basis of $U_0$. Each $D_x$ is a combination of $f_x$ and of indicators of full cliques, and so every element of $U_0$ is a combination of the $f_x$ and of indicators of full cliques. By \eqref{reproduce} we therefore have $w_i(x)=\ip{\pi_x}{w_i}$ for every $i$ and every vertex $x$. Bessel's inequality and \eqref{project} give
\[
 \sum_i w_i(x)^2=\sum_i\ip{\pi_x}{w_i}^2\le\norm{\pi_x}^2\le\frac dn .
\]
Summing over $\E$ as before,
\[
 \dim U_0=\sum_{x\in \E}\sum_i w_i(x)^2\le\frac{d|\E|}n .
\]
It remains to count the nonfull members. For any member $C$ we have $1=\sum_{x\in C}1/|C|$. Sum this over the nonfull members, each of which lies in $\E$, and reverse the order of summation. Their number is
\[
 \sum_{x\in \E}q_x,\qquad\text{where}\qquad
 q_x=\sum_{C\ni x,\ |C|<n}\frac1{|C|} .
\]
We call $q_x$ the \emph{charge} at $x$. To bound it, let $C$ be a nonfull member and put $s=|C|-1$. Then $L\le s\le m$ and
\[
 \frac1{|C|}<\frac1s=\frac1m+\frac{\varepsilon_C}s\le\frac1m+\frac{\varepsilon_C}L .
\]
By \eqref{deficit} we have $q_x\le r_x/m+h_x/L$. The dimension of $U$ is at most $\dim U_0$ plus the number of nonfull members. Hence
\[
 \dim U\le\sum_{x\in \E}\Bigl(\frac dn+q_x\Bigr)
 \le\sum_{x\in \E}\Bigl(\frac dm+\frac{r_x}m+\frac{h_x}L\Bigr)
 =\sum_{x\in \E}B_x .
\]
This is \eqref{dim}.

Thus, if $\E$ is not empty, we reach a contradiction as soon as we find, for each $x\in \E$, a nonzero $V_x\in U$ with
\begin{equation}\label{goal}
 B_x\,\frac{\norm{V_x}^2}{V_x(x)^2}<1 .
\end{equation}
For then each term of the left sum in \eqref{dim} exceeds the corresponding term of the right sum. We note for future reference that in \eqref{goal} the number $B_x$ may be replaced, vertex by vertex, by any other upper bound for $d/m+q_x$.

\subsection*{Step 2. Test 1: no edge is repeated}
Under test~1 the members are too large for two of them to share an edge. The weighting $M_x$ is then concentrated at $x$, and \eqref{goal} follows at once.

If two members $C,C'$ share an edge $xy$, then $C\cup C'\subseteq\{x,y\}\cup(\Gamma(x)\cap\Gamma(y))$, a set of $N+2$ vertices. Also $|C\cap C'|\le I$ by Lemma~\ref{overlap}. Hence
\begin{equation}\label{share}
 |C|+|C'|=|C\cup C'|+|C\cap C'|\le N+2+I .
\end{equation}
Under test~1 this is impossible, since $|C|+|C'|\ge2+2L>2+N+I$. So no edge lies in two members.

Fix $x\in \E$ and write $r=r_x$, $h=h_x$. The $r$ members through $x$ meet pairwise in $x$ alone. Each contains at least $L$ neighbours of $x$, so $rL\le k$. Moreover $M_x=h\ind_{\{x\}}$. Take $V_x=M_x$. Then $\norm{V_x}^2=h^2=V_x(x)^2$, and \eqref{goal} reduces to $B_x<1$. Each term of the charge $q_x$ is at most $1/L$, so that $q_x\le r/L$. By the remark after \eqref{goal} we may replace $B_x$ by
\[
 \frac dm+\frac rL\le\frac dm+\frac k{L^2}
 =\frac{d(1+c^{-2})}m<1 .
\]
This is \eqref{goal}, and test~1 is disposed of.

\subsection*{Step 3. Test 2: repetition is bounded by excess}
Assume test~2 from now on. Members may now share edges. We show that two members sharing an edge both have large deficit. Since the deficits at $x$ sum to at most $h_x$, there cannot be many such pairs.

Since $I\le3d-1$ we have $N+I\le m+d^2$. Now $|C|+|C'|=2+m(2-\varepsilon_C-\varepsilon_{C'})$. For two members sharing an edge, \eqref{share} then gives
\[
 \varepsilon_C+\varepsilon_{C'}\ge2-\frac{N+I}m\ge1-\theta .
\]
Each deficit is at most $1-c$. Hence each of these two deficits is at least $c-\theta>0$. In particular no full member shares an edge with another member.

Fix $x\in \E$ and write $r=r_x$, $h=h_x$. Two members share an edge at $x$ if they have a common edge through $x$. Let $p$ be the number of members through $x$ that share an edge at $x$ with another member, so that $p\le r$. Let $Q$ be the number of ordered pairs $(C,C')$ of distinct members sharing an edge at $x$. Thus $Q$ measures the repetition at $x$. Put $c_1=c-\theta$ and $c_2=1-2c+\theta$. Then $c_1,c_2>0$. Each deficit in such a pair is at least $c_1$, and we count the surplus: each pair counted by $Q$ has $(\varepsilon_C-c_1)+(\varepsilon_{C'}-c_1)\ge c_2$. Each of the $p$ members concerned lies in at most $2(p-1)$ of the pairs, and its term $\varepsilon_C-c_1$ is nonnegative. Summing over the pairs and using \eqref{deficit},
\[
 c_2Q\le2(p-1)\sum(\varepsilon_C-c_1)\le2p(h-pc_1),
\]
where the sum is over the $p$ members concerned, so that $h-pc_1\ge0$. Clearly also $Q\le p^2$. Thus
\begin{equation}\label{Q}
 Q\le\min\Bigl\{p^2,\frac{2p(h-pc_1)}{c_2}\Bigr\}\le {\kappa}_0h^2\le \kappa h^2 .
\end{equation}
To see the middle inequality in \eqref{Q}, put $\zeta=p/h$ and divide by $h^2$. We must show that
\[
 \min\Bigl\{\zeta^2,\ \frac{2\zeta(1-c_1\zeta)}{c_2}\Bigr\}\le\kappa_0
 \qquad(\zeta\ge0).
\]
The two curves meet at $\zeta_0=2/(1-\theta)$, because $c_2+2c_1=1-\theta$. For $\zeta\le\zeta_0$ the minimum is $\zeta^2$, which is at most $4/(1-\theta)^2$. For $\zeta\ge\zeta_0$ the minimum is the second curve. Its greatest value is $1/(2c_1c_2)$, taken at $\zeta=1/(2c_1)$. If $1/(2c_1)\le\zeta_0$, that is, if $4c\ge1+3\theta$, the second curve decreases beyond $\zeta_0$, and the minimum never exceeds $4/(1-\theta)^2$. Otherwise the minimum is at most $1/(2c_1c_2)$, which is at least $4/(1-\theta)^2$. These are the two cases in the definition of ${\kappa}_0$. In either case ${\kappa}_0\ge4/(1-\theta)^2\ge4$, and so ${\kappa}\ge4$.

It remains to bound the weights of $M_x$ on the neighbours of $x$. Let $m_y=m_{xy}$ be the number of members containing the edge $xy$, so that $M_x(y)=m_y-1$, and put $J=\sum_{y\sim x}(m_y-1)$. Counting triples $(y,C,C')$ with $y\ne x$, $C\ne C'$ and $x,y\in C\cap C'$, and using Lemma~\ref{overlap}, we find
\[
 \sum_{y\sim x}m_y(m_y-1)=\sum_{(C,C')}(|C\cap C'|-1)\le tQ .
\]
Here the sum is over the $Q$ pairs. Therefore
\begin{equation}\label{row}
 \sum_{y\sim x}(m_y-1)^2=\sum_{y\sim x}m_y(m_y-1)-J\le tQ-J .
\end{equation}
The left side is $\sum_{y\ne x}M_x(y)^2$.

\subsection*{Step 4. Test 2: three ranges of the excess}
We keep $x\in \E$ fixed and verify \eqref{goal}. For small and moderate excess the weighting $V_x=M_x$ suffices, with two different estimates for $Q$. For large excess $M_x$ must be modified. Put
\[
 h_0=\frac d{\sqrt {\kappa}-1}\le d,\qquad z=\frac{rL}k=\frac{rc}d .
\]
Here $z$ compares the $rL$ neighbours of $x$ that the $r$ members would need if they met in $x$ alone with the $k$ available. Thus for $z>1$ repeated edges at $x$ are forced. The value $h_0$ is where the two estimates $\kappa h^2$ and $r^2=(d+h)^2$ for $Q$ coincide. The first is the smaller for $h\le h_0$, the second for $h\ge h_0$. Since $1/m=c/L$, we have
\begin{equation}\label{Bx}
 B_x=\frac{2d+h}m+\frac hL
 =\frac dL\Bigl(2c+(1+c)\frac hd\Bigr).
\end{equation}

\smallskip
\noindent\emph{Small excess: $h\le h_0$.} Take $V_x=M_x$. By \eqref{row} and \eqref{Q},
\[
 \norm{M_x}^2=h^2+\sum_{y\sim x}(m_y-1)^2\le h^2(1+\kappa t) .
\]
By \eqref{Bx} and $h\le h_0$, the left side of \eqref{goal} is at most the first expression in \eqref{two}, which is less than one.

\smallskip
\noindent\emph{Moderate excess: $h\ge h_0$ and $z\le1$.} Again take $V_x=M_x$, but now use $Q\le p^2\le r^2$. The left side of \eqref{goal} is at most
\[
 \phi(h)=\left(\frac{2d}m+\frac{1+c}{L}h\right)
 \left(1+t\Bigl(1+\frac dh\Bigr)^2\right).
\]
On expansion $\phi$ is the sum of a constant, a positive multiple of $h$, and nonnegative multiples of $1/h$ and $1/h^2$. So $\phi$ is convex for $h>0$. The condition $z\le1$ says that $h\le d/c-d$. At $h=h_0$ we have $1+d/h=\sqrt {\kappa}$, and $\phi$ equals the first expression in \eqref{two}. At $h=d/c-d$ we have $1+d/h=1/(1-c)$ and $2d/m+(1+c)h/L=(1+c^2)d/(cL)$, and $\phi$ equals the second. Both are less than one. Since $\phi$ is convex, $\phi(h)<1$ throughout the range.

\smallskip
\noindent\emph{Large excess: $z>1$.} Now the members through $x$ are too many to meet in $x$ alone, and the estimate for $M_x$ alone can be too large. We therefore modify $M_x$ by putting
\[
 V_x=M_x-(z-1)D_x .
\]
Both $M_x$ and $D_x$ lie in $U$. Subtracting a multiple of $D_x$ lowers the weights on the neighbours of $x$, where the repetition lies, at some cost to the weight at $x$. Since $D_x(x)\le d$, the weight at $x$ satisfies
\[
 V_x(x)\ge h-(z-1)d=r-zd=r(1-c)>0 .
\]
For $y\sim x$, by Step~3 at most one full member contains the edge $xy$, and none does if $m_y\ge2$. So $D_x(y)$ is zero or one, and it is one whenever $m_y\ge2$. At all other vertices $y\ne x$ it vanishes. It follows that $\sum_{y\sim x}D_x(y)(m_y-1)=J$ and $\sum_{y\ne x}D_x(y)^2\le k$. With \eqref{row} and $Q\le r^2$ this gives
\[
 \sum_{y\ne x}V_x(y)^2
 =\sum_{y\sim x}(m_y-1)^2-2(z-1)J+(z-1)^2\sum_{y\ne x}D_x(y)^2
 \le tr^2-(2z-1)J+(z-1)^2k .
\]
Now $J=\sum_{C\ni x}(|C|-1)-k\ge rL-k=(z-1)k$. Hence
\[
 \sum_{y\ne x}V_x(y)^2\le tr^2-z(z-1)k .
\]
In particular $tr^2-z(z-1)k\ge0$, so the lower bound for $V_x(x)$ may be used below. As in Step~2 we use $q_x\le r/L$. This replaces $B_x$ by $d/m+r/L$, which is at most $(1+c^2)r/L$ because $d/m=cd/L<c^2r/L$ when $r>d/c$. Using $r=zd/c$ and $rL=zk$, we see that the left side of \eqref{goal} is at most
\[
 (1+c^2)\frac rL\left(1+\frac{tr^2-z(z-1)k}{r^2(1-c)^2}\right)
 =(1+c^2)\left\{\frac{zd}{cL}
 +\frac{ztd/(cL)-(z-1)}{(1-c)^2}\right\}.
\]
This is linear in $z$. At $z=1$ it is the second expression in \eqref{two}, which is less than one. Its slope is that expression less $(1+c^2)/(1-c)^2$. Since $(1+c^2)/(1-c)^2>1$, the slope is negative. Hence \eqref{goal} holds for every $z>1$.

\smallskip
In all three ranges \eqref{goal} holds. By Step~1 the set $\E$ is empty. Thus every vertex lies on exactly $d$ members, all of them full, and these partition its neighbourhood after deletion of the vertex.

\subsection*{The lines return}
We finish as in the proof of Bruck's Theorem~4.1 \cite[pp.~445--446]{Bruck}. Every edge belongs to exactly one full clique, and each vertex is on $d$ full cliques. Regard these as lines. By Lemma~\ref{full}, a vertex off a line has $d-1$ neighbours on it. They determine $d-1$ distinct lines through the vertex, since two of them on a common line through the vertex would put an edge in two full cliques. The remaining line through the vertex contains none of these neighbours, and so is disjoint from the given line. Thus there is exactly one such line through the vertex. Two distinct lines disjoint from a third cannot meet, since their intersection would lie on two lines disjoint from the third. Disjointness or equality is therefore an equivalence relation on lines. Each class partitions the vertices into $n$ lines, since a vertex off a line lies on exactly one line disjoint from it. Lines of different classes meet, and only once, since two common vertices would put an edge in two lines. There are $d$ classes, one for each line through a given vertex. This gives a net of degree $d$ with collinearity graph $G$. Thus the lines, forgotten in Section~\ref{graph}, have returned.

It remains to show that the net is unique. Every line of any such net must be a full clique, and its $d$ lines through any vertex exhaust the $d$ full cliques through that vertex. This proves uniqueness, and with it Theorem~\ref{cover}. \qed

\medskip
The covering theorem of the introduction is now a matter of choosing $c$.

\begin{proof}[Proof of Theorem~\ref{netcover}]
We apply Theorem~\ref{cover} to the graph of missing pairs, with a value of $c$ for which $1+cm\le4d\sqrt n$. Each of the given partial transversals then extends to a member of $\calC$, so that $\calC$ covers the edges. Recall that $\theta=d^2/m$. Here $m\ge16d^2-1\ge15d^2$, so $\theta\le1/15$, and $4d\sqrt n>4\sqrt\theta\,m$. Test~1 needs $c>1/2$, and such a $c$ is available only when $\theta$ is not too small. Otherwise we take $c$ of order $\sqrt\theta$ and use test~2.

\smallskip
\noindent\emph{The case $\theta>1/36$.} Take $c=3/5$. Then $1+cm\le2m/3$, since $m\ge15$, and $2m/3<4\sqrt\theta\,m<4d\sqrt n$, since $\theta>1/36$. Test~1 holds. Indeed $I\le\mu$ gives $N+I\le m+2d^2$, and $2d^2<m/5$ since $\theta<1/10$. Also $d(1+c^{-2})=34d/9<m$.

\smallskip
\noindent\emph{The case $\theta\le1/36$.} Take $c=3\sqrt\theta$, so that $L=3d\sqrt m$. Again $1+cm\le4d\sqrt n$, since $d\sqrt m\ge1$. We verify test~2 with $\kappa=\kappa_0$. Now $\theta=c^2/9<c$ and $c\le1/2$. Also $2d^2/L=2\sqrt\theta/3\le1/9$, so the definition of $I$ gives $I\le9(d-1)/8<3d-1$. Thus the first two conditions of test~2 hold. We have $c\kappa<2.2$. Indeed the first branch gives $c\kappa\le2/(1-1/36)^2$. In the second branch $4c<1+3/36$, so $c<.271$ and $c\kappa\le[2(1-c/9)(1-2c)]^{-1}<1.2$. Since $\kappa\ge4$ we have $(1+c)/(\sqrt\kappa-1)\le1+c$ and $1+\kappa t\le\kappa I$. Since $I\le9d/8$ and $d^2/(cL)=1/9$, we have $dI/L\le c/8$. Hence the first expression in \eqref{two} is at most $(1+3c)c\kappa/8<1$. Likewise $1+t/(1-c)^2\le I/(1-c)^2$, and the second is at most $(1+c^2)/(8(1-c)^2)<1$.

\smallskip
In either case Theorem~\ref{cover} applies. A maximal partial transversal of size at least $4d\sqrt n$ is a member of $\calC$, hence full, which is to say a transversal. Each noncollinear pair is an edge, and so lies in exactly one of these. Finally the full cliques form the unique net of degree $d$ with collinearity graph $G$. Adjoining its classes gives the unique completion.
\end{proof}

\section{Finding the cover}\label{density}
It remains to find the large cliques. For an edge $xy$ let $K=\N(x)\cap\N(y)$, and write $a_{xy}$ for the average degree of $G[K]$. Thus $K$ has $\lambda$ vertices, and a clique of $G[K]$ together with $x$ and $y$ is a clique of $G$ containing the edge $xy$. We first obtain a lower bound on $a_{xy}$ and then use a second count inside $G[K]$ to force a clique of the required size.

We shall need the following path count of Spielman \cite{Spielman}, in the form given by Babai and Wilmes \cite[Lemma 3.1]{BW}. It is applied to $G[\N(x)]$.

\begin{lemma}[{\cite{Spielman}; see \cite[Lemma 3.1]{BW}}]\label{paths}
For every edge $xy$,
\[
 a_{xy}\ge \lambda-1-\frac{(k-\lambda-1)(\mu-1)}{\lambda}
 \ge n-(d-1)^3-3 .
\]
\end{lemma}
\begin{proof}
In the $\lambda$-regular graph on $\N(x)$, count edges between $K$ and $Y=\N(x)\setminus(K\cup\{y\})$. A vertex of $K$ has $\lambda$ neighbours in $\N(x)$: the vertex $y$, its neighbours in $K$, and the rest in $Y$. Also $|Y|=k-\lambda-1$. Each vertex of $Y$ has at most $\mu-1$ neighbours in $K$ since it misses $y$ and has $x$ as a common neighbour with $y$. Hence
\[
 \lambda(\lambda-1-a_{xy})=e(K,Y)\le(k-\lambda-1)(\mu-1).
\]
Use $k-\lambda-1=(d-1)(n-d+1)$ and $\lambda\ge n$ to obtain $a_{xy}\ge\lambda-1-(d-1)(\mu-1)=n-(d-1)^3-3$.
\end{proof}

The second count is made one neighbourhood deeper. It adapts the argument of Metsch's clique partition lemma as presented in \cite[Lemma 3.2]{BW}. The difference is that we sum over the vertices of a graph whose degrees need not be equal.

\begin{lemma}\label{local}
Let $H$ be a graph with $N\ge1$ vertices, average degree $a$ and clique number $\omega$. Suppose every pair of distinct nonadjacent vertices has at most $\nu$ common neighbours. With $\tau_+=\max\{\tau,0\}$ for real $\tau$,
\[
 (a-\omega+1)_+(a-\nu+1)_+\le 2\nu(N-1-a).
\]
\end{lemma}
\begin{proof}
For $v\in V(H)$ let $S_v$ be the set of neighbours of $v$ in $H$, and $q=q_v$ its size. For $u\in S_v$ put $b_v(u)=q-1-\deg_{H[S_v]}(u)$. Thus $b_v(u)$ counts the vertices of $S_v$ other than $u$ that miss $u$.

If $u,u'\in S_v$ are distinct and nonadjacent, their neighbours in $S_v$ lie among the $q-2$ vertices other than $u,u'$. Since $v$ is a further common neighbour, we have
\[
 \nu\ge 1+|S_u\cap S_{u'}\cap S_v|
 \ge 1+(q-1-b_v(u))+(q-1-b_v(u'))-(q-2).
\]
Hence $b_v(u)+b_v(u')\ge q-\nu+1$. Call $u\in S_v$ \emph{heavy} if $b_v(u)<(q-\nu+1)/2$. The heavy vertices form a clique, and adjoining $v$ shows that there are at most $\omega-1$ of them. Each of the other vertices of $S_v$, at least $q-\omega+1$ in number, has $b_v(u)\ge(q-\nu+1)/2$. Thus
\[
 2\sum_{u\in S_v} b_v(u)\ge(q-\omega+1)_+(q-\nu+1)_+ .
\]
Counting ordered nonadjacent pairs with a marked common neighbour gives
\[
 \sum_v\sum_{u\in S_v} b_v(u)
 =\sum_{\substack{u\ne z\\u\not\sim z}}|S_u\cap S_z|
 \le \nu N(N-1-a).
\]
There are $N(N-1-a)$ ordered pairs of distinct nonadjacent vertices. For $q_1=\max\{\omega-1,\nu-1\}$ and $q_0=\min\{\omega-1,\nu-1\}$ the function
\[
 (\tau-\omega+1)_+(\tau-\nu+1)_+=(\tau-q_1)_+^2+(q_1-q_0)(\tau-q_1)_+
\]
is convex. Since the degrees have mean $a$, Jensen's inequality gives
\[
 N(a-\omega+1)_+(a-\nu+1)_+\le\sum_v(q_v-\omega+1)_+(q_v-\nu+1)_+
 \le2\nu N(N-1-a).
\]
This is the claim.
\end{proof}

Thus if $a>\nu-1$ then $\omega\ge a+1-2\nu(N-1-a)/(a-\nu+1)$: a nearly complete graph in which nonadjacent vertices have few common neighbours contains a large clique.

\subsection{A numerical criterion}
We now combine the two lemmas. The result is a test, in two forms, for every edge to lie in a large clique.
\begin{proposition}\label{criterion}
Let $0<c<1$. With $m=n-1$, $L=cm$ and $N=\lambda$, put
\[
 \nu=\mu-2,\quad b_0=\frac{(d-1)(\mu-1)(n-d+1)}{N},
 \qquad a_0=N-1-b_0 .
\]
Assume $a_0>\nu$ and $L>\nu$. Every edge lies in a clique of size at least $1+L$ if either of the following holds:
\begin{align}
 a_0+2-L&\ge 2\nu b_0/(a_0-\nu+1),\label{old}\\
 (1-2\nu/(L-\nu))a_0&>L+\nu((N-1)/a_0-1).\label{nested}
\end{align}
\end{proposition}
We call \eqref{old} and \eqref{nested} the \emph{local tests}, to distinguish them from the covering tests of Theorem~\ref{cover}. The first applies Lemma~\ref{local} to $G[K]$ itself. The second applies it inside the neighbourhood of each vertex of $G[K]$.
\begin{proof}
Fix an edge $xy$, and suppose that it lies in no clique of size at least $1+L$. Let $a=a_{xy}$, and let $\omega$ be the clique number of $H=G[K]$. Adjoining $x,y$ to a largest clique of $H$ shows that $\omega+2<1+L$. Lemma~\ref{paths} gives $a\ge a_0$. Two nonadjacent vertices of $K$ have $x,y$ as common neighbours outside $K$, which leaves at most $\nu$ inside. Thus Lemma~\ref{local} applies to $H$, which has $N$ vertices, and to its induced subgraphs.

\smallskip
\noindent\emph{The test \eqref{old}.} By Lemma~\ref{local},
\[
 \omega\ge a+1-\frac{2\nu(N-1-a)}{a-\nu+1}
 \ge a_0+1-\frac{2\nu b_0}{a_0-\nu+1},
\]
since the middle expression increases with $a$, and $N-1-a_0=b_0$. By \eqref{old} the right side is at least $L-1$, contradicting $\omega+2<1+L$.

\smallskip
\noindent\emph{The test \eqref{nested}.} We shall need the following consequence of Lemma~\ref{local}. In an induced subgraph of $H$ on $q$ vertices with clique number at most $\Omega>\nu$, the average degree is at most
\begin{equation}\label{avg}
 \Omega-1+\frac{2\nu q}{\Omega-\nu}.
\end{equation}
This is trivial when the average is at most $\Omega-1$. Otherwise it follows from Lemma~\ref{local} on division by the second factor, which exceeds $\Omega-\nu$. For $v\in K$ write $S_v$ for the neighbourhood of $v$ in $H$, and put $q_v=|S_v|$ and $\chi=(N^{-1}\sum_v q_v^2)^{1/2}$. Write $e(S)$ for the number of edges induced by $S$. For each $v$ there are $q_v(q_v-1)-2e(S_v)$ ordered pairs of distinct nonadjacent vertices in $S_v$. Counting ordered nonadjacent pairs with a marked common neighbour, as in the proof of Lemma~\ref{local}, gives
\begin{equation}\label{count}
 \chi^2-a-N^{-1}\sum_v 2e(S_v)\le \nu(N-1-a).
\end{equation}
If $q_v>0$, the clique number of $H[S_v]$ is less than $L$, so \eqref{avg} with $\Omega=L$ gives $2e(S_v)\le q_v(L-1)+2\nu q_v^2/(L-\nu)$. For $q_v=0$ both sides vanish. Substitution in \eqref{count} gives
\[
 \left(1-\frac{2\nu}{L-\nu}\right)\chi^2
 \le La+\nu(N-1-a).
\]
Under \eqref{nested} the coefficient of $\chi^2$ is positive, since the right side of \eqref{nested} is positive. Since $\chi^2\ge a^2$, dividing by $a$ gives
\[
 \left(1-\frac{2\nu}{L-\nu}\right)a
 \le L+\nu\left(\frac{N-1}a-1\right).
\]
The left side increases with $a$ and the right side decreases. Since $a\ge a_0$, the inequality holds with $a_0$ in place of $a$, contrary to \eqref{nested}.
\end{proof}

\subsection{Persistence}
The tests of Theorem~\ref{cover} and Proposition~\ref{criterion} involve only the numbers $n$, $d$ and $c$. We shall verify them at a real \emph{base order}, and we need to know that they then continue to hold. The bounds $F(d)$ and $F_0(d)$ are not integers in general. No graph is assumed to exist at the base order.

\begin{lemma}[Persistence]\label{persist}
Fix $d\ge3$ and $0<c<1$, and let $n_0\ge d^3$ be real. If test~1 or test~2 of Theorem~\ref{cover} holds at $n_0$, then the same test holds at every order $n\ge n_0$, with the same $c$ and, in test~2, the same ${\kappa}$. If the hypotheses of Proposition~\ref{criterion} hold at $n_0$, with \eqref{old} or with \eqref{nested}, then they hold at every order $n\ge n_0$.
\end{lemma}
\begin{proof}
Let $n$ increase with $c$ fixed. Then $L=cm$ increases, so that $I(L)$ and $\theta$ decrease weakly, and $N/m$ decreases. After division by $m$ the first condition of test~1 reads $2c>N/m+I/m$. Hence test~1 persists. In test~2 the conditions $\theta<c\le1/2$ and $I\le3d-1$ persist. The number ${\kappa}_0$ is nondecreasing in $\theta$ by its two formulas, which agree at the switch. Indeed, on the second branch $4c<1+3\theta$ gives $1-3c+2\theta>(1-c)/3>0$, so the denominator decreases with $\theta$. Since $\theta$ decreases, ${\kappa}_0$ does not increase. Thus the value of ${\kappa}$ used at the base order remains admissible at every larger order. With ${\kappa}$ so fixed, both expressions in \eqref{two} decrease weakly, and test~2 persists. This is why Theorem~\ref{cover} allows any ${\kappa}\ge {\kappa}_0$. We need not ask whether the first expression in \eqref{two} is monotone in ${\kappa}$.

For the local tests put $g=d^2-3d$ and $b_\infty=(d-1)(\mu-1)$, and regard $b_0$ as a function of the real variable $m$. Then
\[
 b_0=b_\infty\left(1-\frac{g+d-1}{m+g+1}\right),\qquad
 b_0-mb_0'\ge b_\infty\left(1-\frac{2(g+d-1)}{m+g+1}\right)>g+2 .
\]
For the last inequality use $m+g+1\ge d^3$ and $g+d-1<d^2$, and note that $b_\infty(1-2/d)\ge g+2$ for $d\ge3$. It follows that $b_0/m$ decreases, and that $a_0/m=1+(g-b_0)/m$ and $(a_0+2)/m$ increase. Consequently $(N-1)/a_0=1+b_0/a_0$ decreases. Now divide \eqref{old} and \eqref{nested} by $m$. In each the left side increases and the right side decreases, and the conditions $a_0>\nu$ and $L>\nu$ persist.
\end{proof}

\section{An auxiliary cubic}\label{auxsection}
In the simplest application of the criterion the required cliques are large enough to exclude repeated edges by their sizes alone. This gives a cubic bound with leading coefficient $41/20$. It is the better of our two bounds for $d\le12$.

\begin{theorem}\label{aux}
For $d\ge3$ and $n\ge F_0(d)$ every pseudo net-graph with parameters \eqref{params} is the collinearity graph of a unique net of degree $d$. Every net of order $n$ and deficiency $d$ has a unique completion.
\end{theorem}
\begin{proof}
Note that here and below, all terminating decimals are exact rationals. We verify test~1 of Theorem~\ref{cover} and the local test \eqref{old} at the base order $n_0=F_0(d)$, with one value of $c$, and then appeal to persistence. Here $F_0(d)\ge d^3$, as Lemma~\ref{persist} requires.

At $n=F_0(d)$ we have $N=2.05d^2(d-1)$. Test~1 asks that $2L>N+I$, and we shall see that $I<2d$. Accordingly take $L=N/2+d$. Then $1/2<c=L/m<1$ and $m>5d$, so that $d(1+c^{-2})/m<5d/m<1$. Let $d\ge4$. Then $L>4d(d-1)$, so $1-2(d^2-1)/L>(d-1)/(2d)$ and $I<2d$. Thus $2L=N+2d>N+I$, and test~1 holds at the base order. Let $d=3$. Here we know only that $I\le\mu=2d$, and we may have $2L=N+I$ at the base order. But $(N+I)/m$ decreases strictly as $n$ increases with $c$ fixed, so test~1 holds at every integer order $n\ge F_0(3)=36.9$.

We turn to the local test. At the base order
\[
 b_0=d^3-\frac{102}{41}d^2+\frac{60}{41}d+1-\frac{60d+20}{41d^2}
 <B_0:=d^3-2.48d^2+1.5d+1 ,
\]
since $102/41>2.48$ and $60/41<1.5$. Write $A_0=N-1-B_0$. We have $A_0>\nu$, $L>\nu$, and
\[
 (A_0+2-L)(A_0-\nu+1)-2\nu B_0>0 .
\]
Indeed, expanded in powers of $d-4$, the expression is
\begin{multline*}
 .02625(d-4)^6+.1435(d-4)^5+.06315(d-4)^4\\
 +8.4129(d-4)^3+79.7174(d-4)^2+233.1864(d-4)+222.9504 ,
\end{multline*}
Every coefficient is positive, so the expression is positive for $d\ge4$. At $d=3$ its value is $61.0144$. Since $a_0>A_0$ and $b_0<B_0$, we have $a_0>\nu$, and \eqref{old} holds strictly.

By Lemma~\ref{persist}, and the remark above for $d=3$, test~1 and \eqref{old} hold at every integer order $n\ge F_0(d)$. By Proposition~\ref{criterion} every edge lies in a member of $\calC$, so $\calC$ covers the edges, and Theorem~\ref{cover} gives the net. For the second statement apply the first to the graph of missing pairs, as in the proof of Theorem~\ref{netcover}.
\end{proof}

Let $R$ be the least nonnegative residue of $d+1$ modulo three. The stronger of Metsch's two bounds \cite[Corollary 2.5, p.~108]{Metsch} is $n>M(d)$, where
\[
 3M(d)=8d^3-18d^2+8d+4-2R(d^2-d-1)+\tfrac92 R(R-1)(d-1).
\]
Bounding $R$ by $2$ and discarding the last term, which is nonnegative, gives
\[
 M(d)-F_0(d)\ge\frac{37d^3-257d^2+60d+160}{60}.
\]
The right side exceeds one for $d\ge7$. Then the least integer order admitted by $F_0$ is below the least admitted by Metsch. At $d=5,6$ the sufficient orders from $F_0$ are $195,351$, respectively, whereas Metsch's are $199,359$. Thus even the auxiliary cubic improves on Metsch's sufficient order for every $d\ge5$. For $d=3,4$ it does not: the sufficient orders are $37,95$ against Metsch's $25,82$ and Bruck's $24,82$. The numerical tests of Theorem~\ref{cover} and Proposition~\ref{criterion} can give smaller orders still; see Table~\ref{table}.

\section{The sharper bound}\label{sharp}
To reduce the leading coefficient to one we need to allow overlaps. For large $d$ we also need a better use of the edges in the common neighbourhood. We first establish the local estimate.

\subsection{Removing cliques}
We retain the notation of Proposition~\ref{criterion} and its proof. In the test \eqref{nested} the neighbourhood $S_v$ was treated as a graph with clique number less than $L$. That is wasteful. Here we first remove from $S_v$ its cliques of size at least $D$, which are few by Lemma~\ref{overlap}, and apply \eqref{avg} to what remains, with $D$ in place of $L$.
\begin{lemma}[Clique removal]\label{peellemma}
Let $xy$ be an edge lying in no clique of size at least $1+L$, and put $\chi=(N^{-1}\sum_{v\in K}q_v^2)^{1/2}$, where $q_v$ is the degree of $v$ in $H=G[K]$. For real $D>\mu$ put $j=I(D)$ and $\rho=jN/D^2$. Suppose that $\rho<1$, and put $\bar\rho=(1-\rho)^{-1}$. Then
\begin{equation}\label{peel}
 \left(1-\frac{2\mu}{D-\mu}\right)\chi^2
 \le \bar\rho L^2+\bigl(D+(2\bar\rho-1)\mu+1\bigr)\chi+\mu N .
\end{equation}
\end{lemma}
\begin{proof}
Recall that $\omega<L$. Consider the maximal cliques of $H$ of size at least $D$. On adjoining $x$ and $y$ they become maximal cliques of $G$, of size at least $D+2$. By Lemma~\ref{overlap}, any two of them meet in at most $j$ vertices. Write $l_v$ for the number through $v$ and $S=\sum l_v$. There are at most $S/D$ such cliques. Hence
\[
 S^2/N\le\sum l_v^2\le S+jS^2/D^2,\qquad S\le N\bar\rho,\quad \sum l_v^2\le N\bar\rho^2 .
\]
The first inequality is Cauchy--Schwarz. For the second, $\sum l_v^2$ counts the triples $(v,C,C')$ with $v\in C\cap C'$. Those with $C=C'$ number $S$, and each of the at most $(S/D)^2$ other pairs contributes at most $j$. The last two bounds follow, since $1+\rho\bar\rho=\bar\rho$.

Write $S_v$ for the neighbourhood of $v$ in $H$. In $S_v$ repeatedly remove a maximal clique of the remaining graph of size at least $D$, until none exists. Each removed clique together with $v$ extends to one of the counted maximal cliques. Its intersection with the then remaining graph is exactly the removed clique by maximality, so these extensions are distinct for fixed $v$. Hence at most $l_v$ cliques are removed. Each removal accounts for at most $L^2$ ordered internal edges and $2\mu q_v$ ordered edges across the cut, since any vertex left behind misses a vertex of the removed clique, and so has at most $\mu$ neighbours in it. An empty remainder contributes zero. The final remainder contributes at most $Dq_v+2\mu q_v^2/(D-\mu)$ by \eqref{avg} with $\mu$ in place of $\nu$. This is permitted, since the remainder has clique number less than $D$, and $D>\mu$. Summing the contributions gives
\[
 2e(S_v)\le l_vL^2+2\mu l_vq_v+Dq_v+\frac{2\mu q_v^2}{D-\mu}.
\]
By Cauchy--Schwarz,
\[
 \sum_v l_vq_v\le
 \left(\sum_v l_v^2\right)^{1/2}\left(\sum_v q_v^2\right)^{1/2}
 \le N\bar\rho\chi.
\]
Averaging over $v\in K$ now gives
\[
 N^{-1}\sum_v2e(S_v)\le \bar\rho L^2+2\mu \bar\rho\chi+Da+\frac{2\mu \chi^2}{D-\mu}
\]
with $a=N^{-1}\sum_v q_v$. Use \eqref{count} with $\mu$ in place of $\nu$, combining the terms in $a$ as $(D+1-\mu)a\le(D+1-\mu)\chi$ because $D>\mu$ and $a\le\chi$, to obtain \eqref{peel}.
\end{proof}

Lemma~\ref{peellemma} furnishes a third local test. Since $\chi\ge a\ge a_0$, no edge can lie outside the cliques of size at least $1+L$ if \eqref{peel} fails for every $\chi\ge a_0$. When the coefficient of $\chi^2$ is positive, this says that the positive root of the quadratic in \eqref{peel} is less than $a_0$. This test also persists. Here $D$ is a free parameter. We choose it at the base order and, at larger orders, replace it by the same multiple of $m$. Thus $D/m$ and $L/m$ are fixed. Write \eqref{peel} as a quadratic inequality in $\chi/m$ by dividing by $m^2$. Then $j$, $N/m^2$, $\rho$ and $\bar\rho$ are nonincreasing. When the leading coefficient is positive, the positive root is nonincreasing, whereas $a_0/m$ increases. It therefore suffices to show at the base order that the positive root is less than $a_0/m$.

\subsection{Proof of Theorem~\ref{main}}
By Theorem~\ref{aux} it remains to treat $d\ge13$ at the bound $F(d)$.

To see why $\sqrt2$ occurs, suppose that $n=d^3+\gamma d^{5/2}+o(d^{5/2})$ for fixed $\gamma>0$ as $d\to\infty$. The path count gives $a_0\ge(\gamma+o(1))d^{5/2}$, and the covering test below permits $L\sim d^{5/2}$. If an edge lies in no clique of size at least $1+L$, take $D=2d^{9/4}$ in Lemma~\ref{peellemma}. Then $I(D)=O(d)$ and $\rho=O(d^{-1/2})$. On dividing \eqref{peel} by $d^5$ and writing $\psi=\chi/d^{5/2}$, we obtain
\[
 (1-o(1))\psi^2\le 2+o(1)+o(1)\psi,
\]
since $\bar\rho L^2$ and $\mu N$ each contribute one in the limit. Thus $\psi\le\sqrt2+o(1)$, whereas $\chi\ge a_0$. This gives a contradiction for $\gamma>\sqrt2$. The estimates below make this argument uniform and give an explicit bound for the next term.

We first verify test~2 of Theorem~\ref{cover} for a common choice of $c$, taking $\kappa=\kappa_0$ at the base order and retaining this value at all larger orders. We then show that the required cover exists.
\subsection*{A single covering threshold for $d\ge13$}
Work at the real base order $n=F(d)$. Put
\[
 \xi=d^{-1/4},\qquad \eta=\xi^2=d^{-1/2},\qquad W=m/d^3=1+\sqrt2\,\eta+2.75\xi\eta-\eta^6 .
\]
 We use throughout
\[
 c_0=1+2.6\eta,\qquad c=\eta c_0,\qquad
 L=cm=\ell d^{5/2},\qquad \ell=c_0W,\qquad \theta=\eta^2/W .
\]
Thus $c\sim\eta$ and $L\sim d^{5/2}$, as in the heuristic. Since $d\ge13$ we have $0<\xi<.527$, $0<\eta<.278$ and
\[
 1+1.4\eta+5.2\eta^2\le W\le1+1.42\eta+2.75\xi\eta.
\]
For the lower bound use $\sqrt2+2.75\xi-\xi^{10}\ge1.41+2.74\xi$ and $1.41+2.74\xi\ge1.4+5.2\xi^2$ on this interval. In particular
\[
 \ell-2\eta\ge B(\eta):=1+2\eta+8.84\eta^2+13.52\eta^3,\quad
 \theta<.044,\quad 2\eta/\ell<.24.
\]
The last two bounds follow at $\eta=.278$ using the increasing majorants $\eta^2/(1+1.4\eta+5.2\eta^2)$ and $2\eta/[(1+2.6\eta)(1+1.4\eta)]$. Thus $\theta<c<1/2$. Since $2(d^2-1)/L<2\eta/\ell$ and $(d-1)/d=1-\eta^2$, the definition of $I$ gives
\[
 I/d\le (1-\eta^2)\ell/(\ell-2\eta),\qquad I<3d-1 .
\]
We note for future reference that $d/L=\eta^3/\ell$, and hence $dI/L\le\eta(1-\eta^2)/(\ell-2\eta)\le\eta(1-\eta^2)/B$.

\paragraph{The second inequality in \eqref{two}.} Since $1+t/(1-c)^2\le I/(1-c)^2$ and $dI/(cL)\le(1-\eta^2)/(c_0B)$, it suffices that
\[
 \Phi(\eta):=\frac{c_0B(1-c)^2-(1+c^2)(1-\eta^2)}\eta>0 .
\]
This polynomial is concave on $[0,.278]$. Indeed, its coefficients in ascending order are
\[
 2.6,\ .64,\ -10.896,\ -71.904,\ -114.3168,\ 143.8528,\ 429.55744,\ 237.62752.
\]
Thus $\Phi''$ has only one sign change, is initially negative and is still negative at $.278$. By Descartes' rule it remains negative throughout the interval. Now $\Phi(0)=2.6$ and $\Phi(.278)>.17$. A concave function that is positive at both ends of an interval is positive on it.

\paragraph{The first inequality in \eqref{two}.} Suppose first that $4c<1+3\theta$, the second branch of $\kappa_0$. Since $\theta\le\eta^2$, we have $4\eta+7.4\eta^2<1$ and $\eta<.19$. Use $1+\kappa t\le \kappa I$, $\sqrt {\kappa}\ge2$, $c-\theta\ge \eta(1+1.6\eta)$ and $dI/L\le\eta/B$. The left side of the first inequality in \eqref{two} is at most
\[
 \frac{1+3c}{2(1+1.6\eta)(1-2c)B}<1.
\]
Indeed, denominator minus numerator expands to
\[
 1+.2\eta-8.52\eta^2-30.272\eta^3-192.608\eta^4-374.2336\eta^5-224.9728\eta^6,
\]
which is concave and positive at both endpoints $0,.19$.

For $4c\ge1+3\theta$ use the exact value $\sqrt {\kappa}=2/(1-\theta)$. Then
\[
 2c+\frac{1+c}{\sqrt {\kappa}-1}
 =\frac{1+3c-(1-c)\theta}{1+\theta}.
\]
Here ${\kappa}-1\ge3$. Retaining the subtraction in $1+\kappa t=\kappa I-({\kappa}-1)$, the same left side is bounded by
\[
 \frac{\eta(1+3c)}{\ell-2\eta}
 \left[\frac{4(1-\eta^2)}{(1-\theta)^2(1+\theta)}
 -\frac{3\eta^2(1-2\eta/\ell)}{1+\theta}\right]
 \le \frac{\eta(1+3c)}{B}(4.2-6.36\eta^2).
\]
By $\theta<.044$ and $2\eta/\ell<.24$ we have $1/[(1-\theta)^2(1+\theta)]<1.05$ and $(1-2\eta/\ell)/(1+\theta)>.72$. Finally
\[
 B-\eta(1+3c)(4.2-6.36\eta^2)
 =1-2.2\eta-3.76\eta^2-12.88\eta^3+19.08\eta^4+49.608\eta^5>0.
\]
The derivative has one coefficient sign change and is negative at $0$ and at $.278$. Hence the polynomial decreases on $[0,.278]$, and at $.278$ it exceeds $.017$. Thus test~2 holds at the base order $F(d)$, with $\kappa=\kappa_0$.

\subsection*{Finding the cover for $d\ge13$}
We treat three ranges: $13\le d\le81$, $81\le d\le2401$ and $d\ge2401$. That is, $\xi\ge1/3$, $1/7\le\xi\le1/3$ and $\xi\le1/7$. Set
\[
 A(\xi)=1.41+2.74\xi+3\xi^2,\qquad
 \Lambda(\xi)=(1+2.6\xi^2)(1+1.42\xi^2+2.75\xi^3).
\]
We write $A$, $B$ and $\Lambda$ for $A(\xi)$, $B(\eta)$ and $\Lambda(\xi)$. As with $A_0$ and $B_0$ in Section~\ref{auxsection}, a capital letter denotes an explicit bound for the corresponding quantity: $\ell\le\Lambda$ and $a_0\ge A d^{5/2}$. To check the latter, use $N<2d^3$, $d^2-2d-1>.8d^2$ and
\[
 \frac{b_0}{d^3}=(1-2/d+1/d^3)\left(1-\frac{d^2-2d-1}{N}\right)
 \le (1-2/d+1/d^3)(1-.4/d)\le 1-2/d-3/d^2 .
\]
Substitute in $a_0=m+d^2-3d-b_0$. This gives $a_0\ge m-d^3+3d^2$, and $m-d^3\ge(1.41+2.74\xi)d^{5/2}$ by the lower bound for $W$. We also have $\nu b_0\le d^5$ and $\nu/d^{5/2}\le \xi^2$.

\paragraph{The two elementary local tests.} For $1/3\le \xi\le .527$, \eqref{old} follows from
\[
 A-\Lambda-\frac{2}{A-\xi^2}>0.
\]
For $1/7\le \xi\le1/3$, \eqref{nested} follows from
\[
 A-\Lambda-\frac1A-4.2\xi^2>0.
\]
Here $1-2\xi^2/(\ell-\xi^2)>0$, so we may first replace $a_0$ by $Ad^{5/2}$ in the entire left side of \eqref{nested}. Also $\nu((N-1)/a_0-1)=\nu b_0/a_0\le d^{5/2}/A$. We then use $A/(\ell-\xi^2)\le A/(1+3\xi^2)\le2.1$ by a quadratic inequality. Both displayed differences are concave on their respective intervals. Indeed $A-\Lambda$ has negative second derivative, and $1/(1.41+2.74\xi+i\xi^2)$ is convex for $i=2,3$ by differentiation. At the two endpoints the first difference exceeds $.24,.006$, respectively, and the second exceeds $.14,.19$, respectively. The margin at $\xi=.527$ is narrow, but it suffices.

\paragraph{The local estimate for $0<\xi\le1/7$.} Put $T=d\sqrt m$ and $D=2\xi T$. We have
\[
 L/T=c_0\sqrt W\le(1+2.6\xi^2)(1+.905\xi^2)\le1+4\xi^2
\]
because $\sqrt2+2.75/7<1.81$ gives $W\le1+1.81\xi^2$ on this interval. Since $N/m\le1+\xi^4$ and $I(D)\le d/(1-\xi)$, we have $\rho\le \xi^2(1+\xi^4)/(4(1-\xi))$ and $\bar\rho\le1+\xi^2/2$. Put $\psi=\chi/T$ in \eqref{peel}. Using $\mu/T\le \xi^2$, $1/T\le \xi^4$ gives
\[
 \left(1-\frac{2\xi}{2-\xi}\right)\psi^2
 \le (1+\xi^2/2)(1+4\xi^2)^2+(2\xi+\xi^2+3\xi^4)\psi+1+\xi^4 .
\]
Consequently $\psi<\gamma=\sqrt2+11\xi/4$. Indeed, at $\psi=\gamma$ the left side minus the right side, multiplied by $(2-\xi)/\xi$, exceeds
\[
 5.89-37\xi-13\xi^2-48\xi^3-8\xi^5>0
\]
by expansion, and the quadratic has only one positive root.

On the other hand the second bound in Lemma~\ref{paths} gives $a_0\ge n-d^3+3d^2-3d-2$. Now $F(d)=d^3+\gamma d^{5/2}$. At this order we have
\[
 \gamma d\sqrt{n-1}\le \gamma d^{5/2}+\tfrac12 \gamma^2d^2
 \le \gamma d^{5/2}+3d^2-3d-2
\]
since $\gamma<2$ and $d^2\ge3d+2$. Hence $a_0/T\ge \gamma$, contradicting \eqref{peel} for any $\chi\ge a_0$. With $D/m$ fixed, the positive root of the normalized quadratic in \eqref{peel} remains strictly below $a_0/m$ at all larger orders. Thus in each range a local test holds at the base order, and by persistence at every integer order $n\ge F(d)$. Hence every edge lies in a member of $\calC$, and $\calC$ covers the edges. Test~2 also persists, by Lemma~\ref{persist}. Theorem~\ref{cover} now gives the net, and the statement for nets follows on passing to the graph of missing pairs. This completes the proof of Theorem~\ref{main}. \qed

\section{Numerical examples and consequences}\label{examples}
Table~\ref{table} compares three sufficient orders for each deficiency. The second column is the least order admitted by Metsch's bound $n>M(d)$ of Section~\ref{auxsection}. The third is the least order admitted by Theorem~\ref{main}. The fourth is an order at which the tests of Theorem~\ref{cover} and Proposition~\ref{criterion} hold directly, with $L=cm$ and the value of $c$ given in the last column. Thus the table illustrates the extra latitude in choosing $c$ for a given deficiency. The first three rows use covering test~1. The remaining rows use test~2 with $\kappa=\kappa_0$ at the tabulated order. The local test is \eqref{old} through $d=50$ and \eqref{nested} in the last two rows. The same $c$ works at every larger order by persistence. To check the first inequality in \eqref{two} using only rational arithmetic, one may replace $1/(\sqrt\kappa-1)$ by its upper bound $1$, since $\kappa\ge4$, in every row where test 2 is used. These orders need not be minimal.
\begin{table}[H]\centering\small
\caption{Sufficient orders for unique completion.}\label{table}
\begin{tabular}{rrrrr}\toprule
$d$&$\lfloor M(d)\rfloor+1$&$\lceil\min\{F(d),F_0(d)\}\rceil$&Numerical test&$10^6c$\\\midrule
5 & 199 & 195 & 185 & 550\,550\\
8 & 1\,005 & 879 & 862 & 529\,428\\
12 & 3\,691 & 3\,140 & 3\,105 & 519\,712\\
13 & 4\,711 & 3\,942 & 3\,901 & 499\,929\\
18 & 13\,455 & 9\,612 & 8\,899 & 376\,651\\
19 & 15\,777 & 11\,158 & 10\,254 & 356\,859\\
20 & 18\,989 & 12\,857 & 11\,743 & 338\,626\\
25 & 37\,259 & 23\,888 & 21\,437 & 266\,872\\
50 & 318\,469 & 168\,282 & 157\,221 & 168\,602\\
100 & 2\,594\,034 & 1\,228\,384 & 1\,174\,377 & 112\,929\\
1\,000 & 2\,659\,340\,334 & 1\,060\,185\,746 & 1\,051\,794\,970 & 32\,847\\
\bottomrule
\end{tabular}
\end{table}
In the table the ratio of the second column to the third grows with $d$. Its limit is $8/3$, the ratio of the leading coefficients. The gain of the fourth column over the third ranges from under one per cent to about ten per cent.

\medskip
\noindent\textbf{Arrays and Latin squares.} Take the runs of an index-one orthogonal array of strength two as points and each factor's level sets as a parallel class. This is a net of order $n$, whose degree is the number of factors. For $d\ge3$ and $n\ge\min\{F(d),F_0(d)\}$, an array with $n+1-d$ factors on $n$ symbols extends to $n+1$ factors, uniquely up to ordering the added factors and labelling their levels. Taking two factors as row and column coordinates gives the corresponding completion of any $n-1-d$ mutually orthogonal Latin squares of order $n$ to a complete set.

\noindent\textbf{Below cubic order.} The order condition in Theorem~\ref{netcover} is quadratic in $d$. The cubic term is the price we pay for allowing each vertex of $Y$ in Lemma~\ref{paths} up to $\mu-1$ neighbours in $K$. A sharper bound on the average might suffice.

To make this precise, put $T_0=d\sqrt n$, and suppose that $a_{xy}\ge9T_0/2$ for every edge $xy$. This forces $n\ge18d^2$. Indeed, recall that $4n>d^2$. If $n<18d^2$, then $1/2<\zeta=\sqrt n/d<\sqrt{18}$, so
\[
 \frac{a_{xy}}{d\sqrt n}<\frac{\lambda}{d\sqrt n}
 <\zeta+\frac1\zeta<\frac92
\]
by convexity of $\zeta+1/\zeta$ and its values at the two endpoints, contrary to the hypothesis.

Now let $xy$ be an edge, and let $\omega$ be the clique number of $G[K]$, where $K=\N(x)\cap\N(y)$. If $\omega<4T_0$, Lemma~\ref{local} with $\nu=\mu-2$ gives
\[
 \frac{17T_0^2}{8} < (a_{xy}-\omega+1)(a_{xy}-\mu+3)
 \le 2(\mu-2)(\lambda-1-a_{xy})\le\frac{17T_0^2}{8},
\]
since $\mu\le T_0/4$ and $\lambda\le17n/16$. This is absurd. Hence $\omega\ge4T_0$, and $xy$ lies in a clique of size at least $4d\sqrt n+2$. Thus $a_{xy}\ge9T_0/2$ on every edge would give the cover required by Theorem~\ref{netcover}, and with it the completion.

Koolen et al.~\cite[Remark A.2(3)]{KLMP} consider it likely that a quadratic bound, as envisaged by Bruck, is beyond the current methods. We ask whether one can improve the exponent at all.

\begin{quote}
\noindent\textbf{Question.} Does there exist a constant $0<\eta<1$ such that, for all sufficiently large $d$, every net of order $n\ge d^{3-\eta}$ and deficiency $d$ has a completion?
\end{quote}

\section*{Acknowledgements}
The author acknowledges the support of the Natural Sciences and Engineering Research Council of Canada (NSERC), funding reference number RGPIN-2019-04103. L'auteur remercie le Conseil de recherches en sciences naturelles et en g\'enie du Canada (CRSNG) de son soutien, num\'ero de r\'ef\'erence RGPIN-2019-04103.


\small
\begin{thebibliography}{9}
\setlength{\itemsep}{1pt}
\bibitem{BW} L. Babai and J. Wilmes, Asymptotic Delsarte cliques in distance-regular graphs, \emph{J. Algebraic Combin.} \textbf{43} (2016), 771--782. \href{https://arxiv.org/abs/1503.02746}{arXiv:1503.02746}.
\bibitem{Bose} R.~C. Bose, Strongly regular graphs, partial geometries and partially balanced designs, \emph{Pacific J. Math.} \textbf{13} (1963), 389--419.
\bibitem{Bruck} R.~H. Bruck, Finite nets. II. Uniqueness and imbedding, \emph{Pacific J. Math.} \textbf{13} (1963), 421--457.
\bibitem{DGMN} R. Dbouk, J. Germany, A.~E. Mouawad and S. Najem, Probing the symmetries of strongly regular graphs and a resolution of two conjectures of Babai, \href{https://arxiv.org/abs/2612.24914}{arXiv:2612.24914} (2026).
\bibitem{KLMP} J.~H. Koolen, C. Lv, G. Markowsky and J. Park, An improved bound for strongly regular graphs with smallest eigenvalue $-m$, \emph{Combinatorica} \textbf{46} (2026), article 34. \href{https://doi.org/10.1007/s00493-026-00229-8}{\mbox{doi:10.1007/s00493-026-00229-8}}. \href{https://arxiv.org/abs/2506.04964}{arXiv:2506.04964}. Lemma numbers refer to the published version.
\bibitem{Metsch} K. Metsch, Improvement of Bruck's completion theorem, \emph{Des. Codes Cryptogr.} \textbf{1} (1991), 99--116. \href{https://doi.org/10.1007/BF00157614}{doi:10.1007/BF00157614}.
\bibitem{Neu} A. Neumaier, Strongly regular graphs with smallest eigenvalue $-m$, \emph{Arch. Math. (Basel)} \textbf{33} (1979), 392--400.
\bibitem{Spielman} D.~A. Spielman, Faster isomorphism testing of strongly regular graphs, in \emph{Proc. 28th Annual ACM Symposium on Theory of Computing}, ACM, New York, 1996, 576--584.
\end{thebibliography}
\end{document}